\documentclass[11pt,a4paper,reqno]{amsart}
\usepackage[T1]{fontenc}
\usepackage[utf8]{inputenc}
\usepackage{lmodern}
\usepackage{amsmath,amssymb,amsthm}
\usepackage{microtype}
\usepackage[a4paper,margin=30mm]{geometry}
\usepackage{enumitem}
\usepackage{tikz}
\usetikzlibrary{arrows.meta,positioning}
\usepackage[unicode,colorlinks=true,linkcolor=blue!45!black,citecolor=blue!45!black,urlcolor=blue!45!black]{hyperref}
\hypersetup{pdftitle={Research announcement: Smale's density conjecture for closed surfaces},
 pdfauthor={Katsutoshi Shinohara}}

\newtheorem{mainthm}{Theorem}

\newtheorem*{maincor}{Corollary}
\newtheorem{proposition}{Proposition}[section]
\newtheorem{lemma}[proposition]{Lemma}
\newtheorem{theorem}[proposition]{Theorem}
\theoremstyle{definition}

\theoremstyle{remark}
\newtheorem{remark}[proposition]{Remark}
\numberwithin{equation}{section}

\newcommand{\Diff}{\operatorname{Diff}}
\newcommand{\CR}{\operatorname{CR}}
\newcommand{\Per}{\operatorname{Per}}
\newcommand{\diam}{\operatorname{diam}}
\newcommand{\Inv}{\operatorname{Inv}}
\newcommand{\R}{\mathbb R}
\newcommand{\Z}{\mathbb Z}
\newcommand{\eps}{\varepsilon}
\newcommand{\norm}[1]{\lVert #1\rVert}
\newcommand{\abs}[1]{\lvert #1\rvert}
\newcommand{\cU}{\mathcal U}
\newcommand{\cR}{\mathcal R}
\newcommand{\hypT}{\textup{(T)}}
\newcommand{\hypH}{\textup{(H)}}
\newcommand{\arxiv}[1]{\href{https://arxiv.org/abs/#1}{arXiv:#1}}

\begin{document}

\title[Smale's density conjecture for closed surfaces]{Research 
announcement: Smale's density conjecture for closed surfaces}

\author{Katsutoshi Shinohara}
\address{Hitotsubashi University, Naka 2-1, Kunitachi, Tokyo, Japan}
\email{ka.shinohara@r.hit-u.ac.jp}

\date{23 December 2026}


\begin{abstract}
Smale's density conjecture for surfaces asserts that the diffeomorphisms
satisfying Axiom~A and the no-cycle condition are dense in the space of
$C^1$ diffeomorphisms of every closed surface. We present three theorems,
stated in three research manuscripts produced with 
ChatGPT-6.3 Astra, and
prove that together they imply the conjecture. The first concerns
aperiodic compact invariant sets of generic diffeomorphisms, the second
the chain recurrence class of a hyperbolic saddle, and the third a
simultaneous approximation by diffeomorphisms with hyperbolic chain
recurrent set. We then outline the strategies of their proofs and identify
the technical estimates on which they depend.
\end{abstract}

\maketitle

\section{Introduction}\label{s:intro}

\subsection{On this manuscript}
With the aid of AI (ChatGPT-6.3 Astra), the author has obtained what appears to be a proof of Smale's conjecture,
that is, the density conjecture for surfaces which 
asserts that the diffeomorphisms satisfying Axiom~A and 
the no-cycle condition are dense in the space of
$C^1$ diffeomorphisms of every closed surface.
Although the author has not yet completed a full verification of the proof, an outline is presented here as a preliminary announcement. 
The manuscripts of the full proof are available on the author's website
\cite{I, II, III}. 
As this manuscript condenses a lengthy proof, some passages may be difficult to follow; we ask for the reader's indulgence.

{\bf Disclosure of Use of AI} \quad This manuscript was prepared with the assistance of AI tools (ChatGPT-6.3 Astra and Claude Fable 5.2, Claude Opus 5.5 and Claude Opus 5.6). The author has reviewed the content and takes full responsibility for the final version.

\subsection{Setting and statements}
Throughout, $M$ is a compact smooth surface without boundary, endowed with
a Riemannian metric and the induced distance $d_M$. We allow $M$ to be-
nonorientable and to have finitely many connected components. We write
$\Diff^1(M)$ for the space of $C^1$ diffeomorphisms of $M$ with the $C^1$
topology. A property is \emph{generic} if it holds on a residual subset of
$\Diff^1(M)$, that is, on a set containing a countable intersection of open
dense sets. Chain recurrence, chain classes and hyperbolicity are recalled
in Section~\ref{s:prelim}. A set is \emph{aperiodic} if it contains no
periodic point.

Smale asked whether the diffeomorphisms satisfying Axiom~A are dense.
The answer is negative in dimension at least three, and in the $C^2$
topology on surfaces; see Section~\ref{ss:history}. For the $C^1$ topology
on surfaces the question is open. This note explains a proposed affirmative
answer for closed surfaces. It rests on the following three statements,
which are taken from the manuscripts \cite{I}, \cite{II} and \cite{III}.

\begin{mainthm}[Aperiodic invariant sets; see {\cite[Theorems A and B]{I}}]\label{thm:I}
For generic $f\in\Diff^1(M)$, every aperiodic compact set $K$ with
$f(K)=K$ is totally disconnected. Equivalently, each connected component
of such a set $K$ is a single point.
\end{mainthm}

\begin{mainthm}[The class of a continued saddle; see {\cite[Theorem 1(a)]{II}}]\label{thm:II}
Let $\cU\subset\Diff^1(M)$ be an open set on which a hyperbolic periodic
saddle orbit has a continuation $g\mapsto P_g$, and let $C(P_g,g)$ denote
the whole chain class of $g$ containing $P_g$. Then the set
\[
 \{g\in\cU:\ C(P_g,g)\text{ is hyperbolic}\}
\]
is open and dense in $\cU$.
\end{mainthm}

\begin{mainthm}[Simultaneous approximation; see {\cite[Theorem 1]{III}}]\label{thm:III}
Suppose that $f\in\Diff^1(M)$ satisfies both of the following conditions.
\begin{itemize}[leftmargin=3.2em]
 \item[\hypT] Every aperiodic chain class of $f$ is totally disconnected.
 \item[\hypH] Every chain class of $f$ containing a periodic orbit is hyperbolic.
\end{itemize}
Then every $C^1$ neighborhood of $f$ contains a diffeomorphism $g$ whose
chain recurrent set $\CR(g)$ is hyperbolic.
\end{mainthm}

\begin{maincor}[assuming Theorems \ref{thm:I}, \ref{thm:II} and \ref{thm:III}]
On every closed smooth surface $M$, the diffeomorphisms satisfying Axiom~A
and the no-cycle condition form an open and dense subset of $\Diff^1(M)$.
\end{maincor}

The deduction of the Corollary from the three theorems is complete and is
given in Section~\ref{s:deduction}. It uses only classical results.

\begin{remark}[Status]\label{r:status}
The manuscripts \cite{I}, \cite{II}, \cite{III} have not been refereed.
Theorems \ref{thm:I}--\ref{thm:III} are therefore \emph{proposed}
statements, and the Corollary is conditional on them. Sections
\ref{s:continua}--\ref{s:surgery} are outlines only: they describe the
strategies of the proofs and locate the technical estimates, and they are
not a substitute for the arguments of the manuscripts.
\end{remark}

\begin{remark}[Higher regularity]
The $C^1$ topology is essential. For $r\ge2$ the analogue of
Theorem~\ref{thm:II} in $\Diff^r(M)$ is false, by the persistent
homoclinic tangencies of Newhouse \cite{N70,N79}. The perturbations used
here have fixed small slopes at arbitrarily small scales, so they are
small in $C^1$ but not in $C^{1+\eps}$ for any $\eps>0$. On the other
hand, since $C^\infty$ diffeomorphisms are $C^1$ dense, the Corollary would
imply that every diffeomorphism of $M$ is a $C^1$ limit of $C^\infty$
diffeomorphisms satisfying Axiom~A and the no-cycle condition.
\end{remark}

\subsection{Why three statements are needed}
Theorem~\ref{thm:I} does not exclude aperiodic chain classes that are
Cantor sets. Theorem~\ref{thm:II} controls one marked orbit at a time,
with hyperbolicity constants that may depend on the orbit.
Theorem~\ref{thm:III} addresses both difficulties simultaneously. Its
conclusion concerns a nearby map $g$, and it leaves open the possibility
that the original map $f$ has infinitely many chain classes.

\subsection{Historical background}\label{ss:history}
The problem originates in the search, in the 1960s, for a dense class of
dynamical systems that can be described completely. Peixoto \cite{Pe}
proved that structurally stable flows form an open and dense set on closed
orientable surfaces, and it was hoped for some time that structurally
stable systems are dense in general. Smale \cite{Sm66} showed that they are
not. In his survey \cite{Sm67} he introduced Axiom~A, which requires the
nonwandering set to be hyperbolic and to be the closure of the periodic
points, and the associated spectral decomposition. Together with the
no-cycle condition, Axiom~A implies $\Omega$-stability \cite{Sm70}; in the
$C^1$ topology the converse holds by the work of Ma\~n\'e \cite{Ma88} and
Palis \cite{Pa}. In these terms the Corollary says that $\Omega$-stable
diffeomorphisms are $C^1$ dense on closed surfaces.

Density of Axiom~A fails in higher dimensions. Abraham and Smale \cite{AS}
constructed a $C^1$ open set of diffeomorphisms of a four-dimensional
manifold none of which is $\Omega$-stable, and Simon \cite{Si} gave such an
open set on the three-dimensional torus. On surfaces, Newhouse \cite{N70}
found a $C^2$ open set of diffeomorphisms of the sphere exhibiting
persistent homoclinic tangencies, so that Axiom~A is not dense in the $C^r$
topology for $r\ge2$. He then showed that such open sets contain residual
subsets of diffeomorphisms with infinitely many sinks \cite{N74}, and that
they occur near every surface diffeomorphism with a homoclinic tangency
\cite{N79}. In dimension one, by contrast, hyperbolicity is dense; for
interval and circle maps in the $C^k$ topology this is the theorem of
Kozlovski, Shen and van Strien \cite{KSS}.

Newhouse's construction uses the thickness of dynamically defined Cantor
sets, which is a $C^2$ notion. Ures \cite{U} showed that thickness is
highly discontinuous in the $C^1$ topology, and Moreira \cite{Mo} proved
that regular Cantor sets have no $C^1$-stable intersections. Thus the only
known mechanism obstructing density of hyperbolicity on surfaces is absent
in the $C^1$ topology. The remaining case, the $C^1$ density of
Axiom~A with no cycles on closed surfaces, is the statement recorded as
Smale's conjecture by Abdenur, Bonatti, Crovisier and D\'iaz
\cite{ABCD}; see also the survey \cite{Cr}.

Several partial results are known. Ma\~n\'e \cite{Ma82} proved that a
$C^1$-generic surface diffeomorphism either satisfies Axiom~A or has
infinitely many sinks or sources. Pujals and Sambarino \cite{PS} proved
that every surface diffeomorphism can be $C^1$ approximated by one that
satisfies Axiom~A or by one with a homoclinic tangency, which is the
surface case of a conjecture of Palis. The connecting lemma for
pseudo-orbits of Bonatti and Crovisier \cite{BC} made the chain recurrence
classes the natural pieces of the generic dynamics. Using it, the authors
of \cite{ABCD} reduced the conjecture to two possible obstructions: the
persistence of infinitely many hyperbolic homoclinic classes, and the
existence of a single homoclinic class that robustly exhibits tangencies.
In the present note Theorem~\ref{thm:II} is directed at the second
obstruction, and Theorems \ref{thm:I} and \ref{thm:III} at the first,
including the aperiodic classes.

\subsection{Organization}
Section~\ref{s:prelim} recalls the definitions and the classical results
that are used. Section~\ref{s:deduction} proves the Corollary assuming
Theorems \ref{thm:I}--\ref{thm:III}. Section~\ref{s:roadmap} gives the
dependencies between the proofs, the vocabulary and the conventions of the
outlines. Sections \ref{s:continua} and \ref{s:model} outline the proof of
Theorem~\ref{thm:I}, Sections \ref{s:saddle} and \ref{s:contacts} that of
Theorem~\ref{thm:II}, and Sections \ref{s:finite} and \ref{s:surgery} that
of Theorem~\ref{thm:III}. Section~\ref{s:shared} describes a step shared by
the last two proofs. Section~\ref{s:components} explains the reduction to
connected surfaces and the independence of orientation.

\section{Preliminaries}\label{s:prelim}

\subsection{Chain recurrence}
Let $f$ be a homeomorphism of $M$ and let $\eps>0$. An
\emph{$\eps$-chain} from $x$ to $y$ is a finite sequence
$x=x_0,x_1,\ldots,x_n=y$ with $n\ge1$ and $d_M(f(x_i),x_{i+1})<\eps$ for
$0\le i<n$. 
A point $x$ is \emph{chain
recurrent} if for every $\eps>0$ there is an $\eps$-chain from $x$ to $x$.
The set $\CR(f)$ of chain recurrent points is compact, invariant, and
contains the nonwandering set $\Omega(f)$. Two points of $\CR(f)$ are
equivalent if each can be reached from the other by an $\eps$-chain for
every $\eps>0$. The equivalence classes are compact invariant sets, called
the \emph{chain classes} of $f$ \cite{Co}. We write $C(x,f)$ for the chain
class of $x$, and $C(P,f)$ for the class containing a periodic orbit $P$.

Two elementary properties are used repeatedly. First, limits of pairs
joined by arbitrarily fine chains remain chain related, as one sees by
increasing the errors slightly. Consequently $\CR(f)$, and the class of a
continued hyperbolic periodic orbit, vary upper semicontinuously with $f$:
for $g$ close to $f$ they are contained in any prescribed neighborhood of
the corresponding sets for $f$. The second property is the following.

\begin{lemma}\label{l:connected}
Every connected subset of $\CR(f)$ is contained in a single chain class.
\end{lemma}

\begin{proof}
Two chain recurrent points at distance less than $\eps/2$ are mutually
$\eps$-accessible, as one sees by changing the last vertex of their
$\eps/2$-return chains. A connected set can be traversed in finitely many
such jumps at each tolerance.
\end{proof}

\subsection{Hyperbolicity, Axiom A and cycles}
Let $f\in\Diff^1(M)$. A compact invariant set $\Lambda$ is
\emph{hyperbolic} if there are a continuous invariant splitting
$T_\Lambda M=E^s\oplus E^u$ and constants $C>0$, $0<\lambda<1$ such that
\[
 \norm{Df^n|_{E^s}}\le C\lambda^n,\qquad \norm{Df^{-n}|_{E^u}}\le C\lambda^n
 \qquad(n\ge0).
\]
The dimensions of the two bundles are allowed to differ on disjoint closed
invariant pieces of $\Lambda$; thus sinks, sources and saddle-type sets
are all hyperbolic. For a hyperbolic periodic orbit $O$ we denote by
$W^s(O)$ and $W^u(O)$ the sets of points asymptotic to $O$ in forward and
backward time, respectively.

The diffeomorphism $f$ satisfies \emph{Axiom~A} if $\Omega(f)$ is
hyperbolic and periodic points are dense in $\Omega(f)$. By Smale's
spectral decomposition theorem \cite{Sm67}, $\Omega(f)$ is then a finite
disjoint union of compact invariant transitive sets, the \emph{basic
pieces}. Write $\Lambda\to\Lambda'$ for two basic pieces if some orbit
outside $\Omega(f)$ has its $\alpha$-limit set in $\Lambda$ and its
$\omega$-limit set in $\Lambda'$. The \emph{no-cycle condition} excludes directed loops
$\Lambda_1\to\Lambda_2\to\cdots\to\Lambda_k\to\Lambda_1$ of basic pieces.

\subsection{Classical results}
We collect the three known results on which the deduction relies.

\begin{theorem}[Kupka \cite{Ku}, Smale \cite{Sm63}]\label{t:KS}
For generic $f\in\Diff^1(M)$ every periodic orbit is hyperbolic, and the
stable and unstable manifolds of periodic orbits are transverse.
\end{theorem}

\begin{theorem}[{\cite[Propositions 2.9 and 2.11]{ABCD}}]\label{t:ABCD}
Let $f$ be a diffeomorphism of a compact manifold.
\begin{enumerate}[label=\textup{(\alph*)}]
 \item Every hyperbolic chain class of $f$ is an isolated homoclinic class,
 hence a basic piece: a transitive hyperbolic set with dense periodic points
 that is open in $\CR(f)$.
 \item If $\CR(f)$ is hyperbolic, it consists of finitely many basic pieces.
\end{enumerate}
\end{theorem}

Part (b) is \cite[Proposition~2.11]{ABCD} applied to the filtrating set
$V=M$.

\begin{theorem}[Franke and Selgrade \cite{FS}]\label{t:FS}
If $f$ satisfies Axiom~A and the no-cycle condition, then
$\CR(f)=\Omega(f)$. In particular $\CR(f)$ is hyperbolic.
\end{theorem}

Theorem~\ref{t:FS} is proved in \cite{FS} for flows; the case of
diffeomorphisms follows, for instance, by passing to the suspension flow.
The resulting equivalence between Axiom~A with no cycles and hyperbolicity
of the chain recurrent set is stated in this form in
\cite[Section~1.1]{BBD}.

\section{The deduction of Smale's conjecture}\label{s:deduction}
In this section we assume Theorems \ref{thm:I}, \ref{thm:II} and
\ref{thm:III} and prove the Corollary. The first step obtains the two
hypotheses of Theorem~\ref{thm:III} at the same map.

\begin{proposition}\label{p:T}
Condition \hypT{} holds on a residual subset $\cR_T$ of $\Diff^1(M)$.
\end{proposition}

\begin{proof}
Every aperiodic chain class is an aperiodic compact invariant set, so
Theorem~\ref{thm:I} applies.
\end{proof}

\begin{proposition}\label{p:H}
Condition \hypH{} holds on a residual subset $\cR_H$ of $\Diff^1(M)$.
\end{proposition}

\begin{proof}
For each $n\ge1$ consider the set of pairs $(f,p)\in\Diff^1(M)\times M$
such that $p$ is a hyperbolic saddle of $f$ of least period $n$. By the
implicit function theorem each such pair has a neighborhood
$\cU\times V$ on which the orbit of $p$ has a unique continuation. Since
$\Diff^1(M)\times M$ is second countable, countably many of these
neighborhoods cover the set of pairs. Taking the union over $n$, we obtain
countably many open sets $\cU_i\subset\Diff^1(M)$ with continuations
$g\mapsto P_i(g)$ such that every hyperbolic saddle orbit of every
diffeomorphism is of the form $P_i(g)$. By Theorem~\ref{thm:II} the
exceptional set
\[
 B_i=\{g\in\cU_i:\ C(P_i(g),g)\text{ is not hyperbolic}\}
\]
is relatively closed and nowhere dense in $\cU_i$. Its closure
$\overline{B_i}$ in $\Diff^1(M)$ is nowhere dense too, since
$\overline{B_i}\setminus B_i\subset\partial\cU_i$.

Let $\cR_H$ be the intersection of
$\Diff^1(M)\setminus\bigcup_i\overline{B_i}$ with the residual set of
Theorem~\ref{t:KS}, and let $f\in\cR_H$. Every periodic orbit of $f$ is
hyperbolic. A sink is its entire chain class, because it has a trapping
neighborhood; the same holds for a source in backward time. The chain
class of a saddle orbit is hyperbolic by the choice of the sets $B_i$.
\end{proof}

Because Theorem~\ref{thm:II} is stated for the whole chain class, this
argument never has to identify a generic chain class with a homoclinic
class. The proof of Theorem~\ref{thm:II} itself uses that generic
identification once, in the Jacobian bound of Section~\ref{ss:jac}.

\begin{proof}[Proof of the Corollary]
\emph{Density.} Let $\cU\subset\Diff^1(M)$ be a nonempty open set. By
Propositions \ref{p:T} and \ref{p:H} and Baire's theorem there is
$f\in\cU\cap\cR_T\cap\cR_H$. By Theorem~\ref{thm:III} there is $g\in\cU$
such that $\CR(g)$ is hyperbolic. We show that $g$ satisfies Axiom~A and
the no-cycle condition. By Theorem~\ref{t:ABCD}, $\CR(g)$ is a finite union
of basic pieces, each of which is a chain class with dense periodic points.
Hence
\[
 \CR(g)=\overline{\Per(g)}\subseteq\Omega(g)\subseteq\CR(g),
\]
which proves Axiom~A, and the basic pieces of the spectral decomposition
are exactly the chain classes of $g$. A cycle of distinct basic pieces would
give heteroclinic orbits around a directed loop. Following these orbits,
and making arbitrarily small jumps inside the transitive pieces, one
obtains $\eps$-chains between any two pieces of the loop for every
$\eps>0$. This contradicts the fact that they are distinct chain classes.
A loop consisting of a single piece $\Lambda$ is impossible as well: an
orbit accumulating on $\Lambda$ in both time directions is chain recurrent
by the same argument, so it lies in $\CR(g)=\Omega(g)$.

\emph{Openness.} By the first part and Theorem~\ref{t:FS}, the set of
diffeomorphisms satisfying Axiom~A and the no-cycle condition coincides
with
\[
 \{g\in\Diff^1(M):\ \CR(g)\text{ is hyperbolic}\}.
\]
This set is open, because $\CR(g)$ varies upper semicontinuously with $g$
and hyperbolicity persists, by cone estimates, on a neighborhood of a
hyperbolic set for all nearby maps.
\end{proof}

\begin{remark}
On the open dense set of the Corollary every chain class contains a
periodic orbit. This conclusion comes only after the approximation step of
Theorem~\ref{thm:III}. Total disconnectedness alone, as provided by
Theorem~\ref{thm:I}, would allow aperiodic classes.
\end{remark}

\section{Roadmap, vocabulary and conventions}\label{s:roadmap}

\subsection{How the pieces depend on each other}
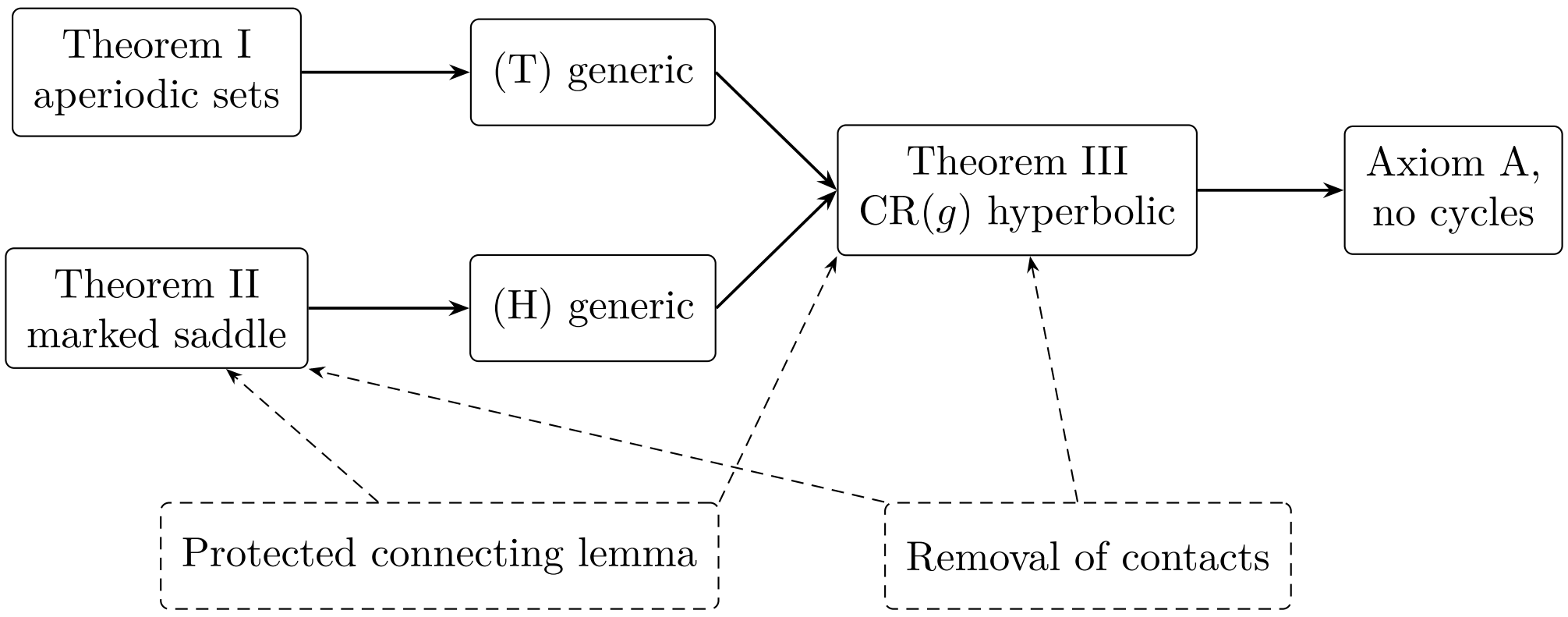
\begin{figure}[ht]
\centering
\begin{tikzpicture}[font=\small,
  box/.style={draw,rounded corners=2pt,align=center,inner sep=5pt,minimum height=9mm},
  tool/.style={draw,rounded corners=2pt,align=center,inner sep=5pt,minimum height=9mm,densely dashed},
  arr/.style={-{Stealth[length=5pt]},line width=.7pt},
  use/.style={-{Stealth[length=4pt]},densely dashed}]
 \node[box] (I)  at (0,2.6)   {Theorem I\\aperiodic sets};
 \node[box] (II) at (0,0.6)   {Theorem II\\marked saddle};
 \node[box] (T)  at (3.7,2.6) {\hypT{} generic};
 \node[box] (H)  at (3.7,0.6) {\hypH{} generic};
 \node[box] (III) at (7.3,1.6) {Theorem III\\$\CR(g)$ hyperbolic};
 \node[box] (C)  at (11.0,1.6) {Axiom A,\\no cycles};
 \node[tool] (CL) at (2.4,-1.5) {Protected connecting lemma};
 \node[tool] (CRm) at (7.9,-1.5) {Removal of contacts};
 \draw[arr] (I)--(T); \draw[arr] (II)--(H);
 \draw[arr] (T.east)--(III.west); \draw[arr] (H.east)--(III.west);
 \draw[arr] (III)--(C);
 \draw[use] (CL)--(II); \draw[use] (CL.north east)--(III.south west);
 \draw[use] (CRm.north west)--(II.south east); \draw[use] (CRm)--(III);
\end{tikzpicture}
\caption{Dependencies. Solid arrows are implications. Dashed arrows mark
tools used inside a proof.}\label{f:roadmap}
\end{figure}

Figure~\ref{f:roadmap} shows the logical structure. Two tools are shared
by the proofs of Theorems \ref{thm:II} and \ref{thm:III}.

The \emph{protected connecting lemma} turns a chain from $x$ to $y$ into an
orbit by a $C^1$-small change that leaves the creases and prescribed
periodic orbits untouched. It adapts the connecting lemma for pseudo-orbits
of Bonatti and Crovisier \cite{BC} to piecewise smooth maps. Every
``generic postcomposition'' in the outlines of Theorems \ref{thm:II} and
\ref{thm:III} relies on it; see \cite[Lemma~4]{II} and
\cite[Appendix~A]{III}.

The \emph{removal of contacts} is described in Section~\ref{s:shared}.

These two arguments appear almost verbatim in both \cite{II} and
\cite{III}. 

\subsection{Vocabulary}\label{ss:vocabulary}
The outlines use the following terms. We recommend that the reader 
look through this list before reading Section~\ref{s:continua}.
\begin{description}[leftmargin=1.5em,itemsep=2pt]
\item[Model] A bi-Lipschitz homeomorphism close to the given diffeomorphism,
 locally a $C^1$ diffeomorphism off a closed exceptional set: finitely many
 curves for the models of \cite{II} and \cite{III}, and a countable locally
 finite family of segments together with Koch boundaries for the model of
 \cite{I}. It is a tool; the final maps are smooth.
 \item[Crease] A curve across which a model has two smooth formulas that agree
 in value and may differ in derivative.
 \item[Contact, hit] A contact is a point of the invariant set under study
 that lies on a crease. A hit is a visit of an orbit to a crease.
 \item[Regular] Avoiding all creases.
 \item[Signed lift] The compact space of orbits together with a choice of
 either derivative at each hit.
 \item[Fold] A contact at which the two derivatives send the incoming fast
 direction to opposite sides of the outgoing slow direction.
 \item[Exit] A point of $W^u(P)$ or $W^s(P)$ outside the chain class of $P$.
 \item[Saturation] The opposite situation: $W^u(Q)\subset C(Q,F)$ or
 $W^s(Q)\subset C(Q,F)$.
\item[Expanding arc] A nontrivial Lipschitz graph, in a local chart, whose
 tangent lines lie in a narrow cone around the fast lines of the signed
 lift. For backward time, the fast lines of the inverse map are used.
 \item[Mean Jacobian] For a periodic orbit $Q$ with $\abs{Q}$ points,
 $j(Q)=\abs{Q}^{-1}\sum_{x\in Q}\log\abs{\det Df_x}$. The orbit is
 \emph{dissipative} if $j(Q)<0$.
 \item[Label] In the removal of contacts, the point $p_{\pm}(s)$ of a crease
 whose unperturbed orbit the contact $s$ follows after the perturbation.
\end{description}

\subsection{Two kinds of models}\label{ss:models}
The model $\Phi$ of \cite{I} and the models $F$ of \cite{II} and
\cite{III} are constructed independently and serve different purposes. We
list separately the properties that the proofs use.

\subsubsection*{The model $\Phi$ for Theorem~\ref{thm:I}}
Let $B$ be the open set of Section~\ref{ss:test}.
\begin{enumerate}[label=\textup{($\Phi$\arabic*)},leftmargin=3.2em]
 \item\label{Phi:approx} \emph{Approximation.} The model $\Phi$ is a bi-Lipschitz
 homeomorphism. It is a uniform limit of $C^2$ Kupka--Smale
 diffeomorphisms in the prescribed open set. For these diffeomorphisms, $B$ is
 persistently covered by the basins of finitely many sinks and sources.
 \item\label{Phi:block} \emph{Expanding blocks.} Orbits that avoid $B$ are
 divided into blocks. The derivative $\Pi$ of a regular controlled block
 of length $r$ satisfies $\norm{\Pi},\norm{\Pi^{-1}}\ge e^{2\kappa r}$.
 Long visits near short saddle orbits satisfy analogous estimates.
 \item\label{Phi:junction} \emph{Junctions.} A velocity that leaves a block
 within $b$ of its most expanded output line enters the next block at
 distance at least $2b$ from the least expanded input line, and keeps at
 least half of its speed. This holds at almost every parameter of a
 Lipschitz path, also after rescaling.
 \item\label{Phi:tails} \emph{Linear tails.} Every orbit that avoids $B$
 meets the exceptional set only finitely many times, so the rescaled maps
 are linear outside a finite interval of times.
\end{enumerate}
Properties \ref{Phi:block}--\ref{Phi:tails} imply that $\Phi$ is
continuum-wise expansive outside $B$ (Section~\ref{s:model}). Together with
\ref{Phi:approx}, this gives Theorem~\ref{thm:I}
(Section~\ref{s:continua}).

\subsubsection*{The models $F$ for Theorems~\ref{thm:II} and~\ref{thm:III}}
Let $K(F)$ be the marked chain class in the case of
Theorem~\ref{thm:II}, and the part of the chain recurrent set that remains
after finitely many regular hyperbolic pieces have been set aside in the
case of Theorem~\ref{thm:III}. The last model obtained before the contacts
are removed has the following properties.
\begin{enumerate}[label=\textup{(F\arabic*)},leftmargin=3.2em]
 \item\label{F:creases} \emph{Finitely many creases.} Near $K(F)$, the map
 $F$ is smooth off finitely many disjoint arcs whose endpoints are not in
 $K(F)$, up to a $C^1$-small postcomposition. It has smoothings in the
 prescribed $C^1$ open set.
 \item\label{F:lift} \emph{Hyperbolic signed lift.} The derivative is
 uniformly hyperbolic of saddle type on the signed lift of $K(F)$, and the
 crease tangents are transverse to both invariant lines.
 \item\label{F:visit} \emph{Single visits.} Every orbit in $K(F)$ meets the
 creases at most once.
 \item\label{F:arcs} \emph{No expanding arcs.} In either time direction,
 $K(F)$ contains no nontrivial Lipschitz graph in a narrow expanding cone.
\end{enumerate}
Under these properties a small perturbation moves $K(F)$ off the creases
(Section~\ref{s:shared}), and a smoothing then preserves its
hyperbolicity. The two proofs differ mainly in how \ref{F:arcs} is
obtained: by an area argument for Theorem~\ref{thm:II}
(Section~\ref{s:contacts}), and by inserting sinks and sources for
Theorem~\ref{thm:III} (Section~\ref{s:surgery}).

\subsection{Conventions}
In Section~\ref{s:deduction}, $f$ is the given map and $g$ the final
diffeomorphism. In the outlines, $\Phi$ denotes the model of \cite{I} and
$F$ the models of \cite{II} and \cite{III}, while $G=b\circ F$ is a
perturbed model. The letters $D$ and $L$ are reserved for the constants in
\eqref{e:room}. Sections \ref{s:continua}--\ref{s:surgery} assume that $M$
is connected; see Section~\ref{s:components}.

\section{Theorem I: how a continuum detects a periodic orbit}\label{s:continua}
A \emph{continuum} is a nonempty compact connected set. The proof of
Theorem~\ref{thm:I} in \cite{I} starts from a stronger assertion at one
prescribed spatial scale.

\begin{proposition}[Finite list at scale $\rho$; see {\cite[Theorem B]{I}}]\label{p:list}
Let $\rho>0$. There is an open and dense subset of $\Diff^1(M)$ on which
the following holds: there are finitely many hyperbolic periodic orbits
$O_1,\ldots,O_k$ such that every continuum of diameter at least $\rho$ meets
$W^s(O_i)$ or $W^u(O_i)$ for some $i$. The same property holds for all
nearby maps with the continued orbits.
\end{proposition}

The continuum in Proposition~\ref{p:list} is arbitrary; it is not assumed
to be invariant.

\begin{proof}[Proof of Theorem~\ref{thm:I} from Proposition~\ref{p:list}]
Let $f$ belong to the intersection of the open dense sets of
Proposition~\ref{p:list} for $\rho=1/j$, $j\ge1$. Let $K$ be a compact
invariant set with a nontrivial connected component $C$. Then $C$ has
diameter at least $1/j$ for some $j$, so it contains a point $x$ of
$W^s(O_i)$ or $W^u(O_i)$ for one of the corresponding orbits. The positive
or negative limit set of $x$ is the whole orbit $O_i$, and it is contained
in $K$. Hence $K$ is not aperiodic.
\end{proof}

The rest of this section and Section~\ref{s:model} outline the proof of
Proposition~\ref{p:list}. It has three steps. First, one constructs a
bi-Lipschitz model $\Phi$ that expands every small continuum outside a
protected set (Proposition~\ref{p:cwexp}, outlined in
Section~\ref{s:model}). Second, this property yields a finite-time test
that holds for all maps uniformly close to $\Phi$, in particular for
smooth ones (Section~\ref{ss:test}). Third, for a smooth map satisfying
the test, every large continuum robustly crosses the stable or unstable
manifold of a periodic orbit, and compactness gives a finite list
(Section~\ref{ss:crossing}).

\subsection{A finite test that survives smoothing}\label{ss:test}
Given a nonempty open subset of $\Diff^1(M)$, the construction 
in \cite[Sections 3--13]{I} produces a
bi-Lipschitz model $\Phi$ and an open set $B\subset M$. 
The model is a uniform limit of $C^2$ Kupka--Smale
diffeomorphisms $q$ in the prescribed open set, and $B$ is persistently
covered by the basins of finitely many sinks and sources. Write
\[
 Y(q)=\Inv(q,M\setminus B)
\]
for the set of points whose full $q$-orbits miss $B$. The model is
constructed so as to have the following property.

\begin{proposition}[see {\cite[Sections 3--12]{I}}]\label{p:cwexp}
The model $\Phi$ is \emph{continuum-wise expansive} on $Y(\Phi)$: there is
$c>0$ such that every nontrivial continuum $C\subset Y(\Phi)$ satisfies
$\diam\Phi^i(C)>c$ for some $i\in\Z$.
\end{proposition}

Proposition~\ref{p:cwexp} is the main step of \cite{I}, and
Section~\ref{s:model} outlines its proof. In the rest of this section we
take it for granted and outline the proof of Proposition~\ref{p:list}. 
We use $\Phi$ only as a homeomorphism of $M$ with this
property; its special structure plays no further role here.
Continuum-wise expansivity involves infinitely many iterates and need not
survive perturbation, but the following finite-time consequence does.

Fix $0<\vartheta<\min(c/20,\rho/4)$. Compactness of the space of continua
in the Hausdorff metric gives an integer $T$ such that, for all
homeomorphisms $q$ uniformly close to $\Phi$,
\begin{equation}\label{e:test}
 C\subset Y(q),\quad \diam C\ge \vartheta
 \quad\Longrightarrow\quad \max_{\abs{i}\le T}\diam q^i (C)>10\vartheta .
\end{equation}
Otherwise there are homeomorphisms $q_k\to\Phi$ uniformly, integers
$T_k\to\infty$ and continua $C_k\subset Y(q_k)$ with $\diam C_k\ge\vartheta$
and $\diam q_k^i(C_k)\le10\vartheta$ for $\abs{i}\le T_k$. A Hausdorff limit
$C$ of a subsequence is a continuum in $Y(\Phi)$, since $M\setminus B$ is
closed, with $\diam C\ge\vartheta$ and $\diam\Phi^i(C)\le10\vartheta<c$ for
all $i\in\Z$, since $q_k^i\to\Phi^i$ uniformly for each fixed $i$. This
contradicts Proposition~\ref{p:cwexp}.

\subsection{Why one large continuum gives a crossing}\label{ss:crossing}
Let us continue the proof of Proposition~\ref{p:list}.
Fix a $C^2$ Kupka--Smale diffeomorphism $q$ in the given open set, so close
to $\Phi$ that \eqref{e:test} holds and $B$ is still covered by the basins
of the continued sinks and sources. From now on we work with $q$ only.

Take a continuum $C\subset Y(q)$ with $\diam C\ge \rho$ and a point
$x\in C$. Intersect $C$ with the closed ball of radius $\vartheta$ centered
at $x$ for the metric $\max_{\abs{i}\le T} d_M(q^i x,q^i y)$. By
connectedness of $C$, the component of $x$ in this intersection meets the
sphere. Shift to a time realizing this distance, and let $H=q$ or
$H=q^{-1}$ be chosen so that the shift is forward. The resulting continuum
has diameter in $[\vartheta,2\vartheta]$, and its preceding $T$ iterates have
diameter at most $2\vartheta$.

Now \eqref{e:test} forces expansion within $T$ forward steps. At the first
time when the diameter exceeds $10\vartheta$, the image contains two
separated subcontinua with diameters in $[\vartheta,2\vartheta]$. Their
preceding $T$ iterates have diameter at most $10\vartheta$, so
\eqref{e:test} again forces expansion in forward time. Repeating the
argument, as in Kato's splitting argument \cite[Theorem~4.1]{Ka}, gives a
binary tree. The bounded waiting times keep
$\diam H^n(C)\ge\eta>0$ for all large $n$. Restarting the tree on a limit
of descendants gives $2^k$ distinguishable orbits in $kT$ steps, hence
topological entropy at least $(\log 2)/T$ on the limit set
$\bigcap_m\overline{\bigcup_{n\ge m}H^n (C)}$.

An ergodic measure of positive entropy on this set has Lyapunov exponents
of both signs, by Ruelle's inequality \cite{Ru} applied to $q$ and to
$q^{-1}$. Since $q$ is of class $C^2$, the results of Buzzi, Crovisier and
Sarig \cite[Definition 2.18 and Proposition 2.19]{BCS} provide an open
quadrilateral of positive measure and of diameter less than $\eta$ whose
sides lie in the stable and unstable manifolds of a hyperbolic periodic
saddle orbit. Some late iterate $H^n(C)$ meets this quadrilateral and
cannot fit inside it, so it crosses a side. Hence $C$ meets the stable or
unstable manifold of this saddle. This property persists for
nearby pairs $(q,C)$. If $C$ is not contained in $Y(q)$, some iterate of $C$ meets $B$, so $C$
meets the stable set of a sink or the unstable set of a source. A finite subcover of the compact space of all continua of
diameter at least $\rho$ gives the required list. The list works on a $C^1$
neighborhood of $q$. Since the initial open set was arbitrary, this proves
Proposition~\ref{p:list}.

\section{Theorem I: why a small continuum must expand}\label{s:model}
This section outlines the proof of Proposition~\ref{p:cwexp}, which is
the difficult part of \cite{I}. We do not describe the construction of
$\Phi$, for which we refer to \cite[Sections 3--13]{I}. Instead we list
the properties of $\Phi$ that the construction provides and explain how
they imply Proposition~\ref{p:cwexp}.

\subsection{Rescaling and the two linear tails}\label{ss:resc}
If continuum-wise expansivity fails, there are nontrivial continua
$C_j\subset Y(\Phi)$ with
\[
 r_j=\sup_{i\in\Z}\diam \Phi^i (C_j)\longrightarrow0 .
\]
Shift time so that $\diam C_j\ge r_j/2$. In charts along an orbit in
$C_j$, divide distances by $r_j$. Passing to subsequences gives plane
continua $C^*_i$ and bi-Lipschitz maps $\Gamma_i$, $i\in\Z$, with
\[
 \Gamma_i(C^*_i)=C^*_{i+1},\qquad \diam C^*_i\le1,\qquad \diam C^*_0\ge1/2 .
\]

The model arranges two properties. First, the maps $\Gamma_i$ are linear
outside a finite interval of times. Second, let
$\gamma_0\colon[0,1]\to\R^2$ be any Lipschitz path, and define $\gamma_i$
for all $i\in\Z$ by $\gamma_{i+1}=\Gamma_i\circ\gamma_i$. 
Then, at almost every
$t$ with $\gamma_0'(t)\neq0$ one has
\begin{equation}\label{e:speed}
 \sup_{i\in\Z}\abs{\gamma_i'(t)}=\infty .
\end{equation}

These two properties imply
Proposition~\ref{p:cwexp}.
Fix integers $i_-\le i_+$ such that
$\Gamma_i$ is linear for $i\ge i_+$ and for $i<i_-$; we call these ranges of
times the two \emph{linear tails}. For $\sigma\in\{+,-\}$ let
\[
 V_\sigma=\operatorname{span}\{x-y:\ x,y\in C^*_{i_\sigma}\}\subset\R^2 .
\]
Each $V_\sigma$ is nonzero, since $C^*_{i_\sigma}$ is the image of $C^*_0$
under a bi-Lipschitz map and so contains more than one point.

\emph{Step 1: the tails are bounded on these spans.} For $n\ge i_+$ let
$A_n=\Gamma_{n-1}\circ\cdots\circ \Gamma_{i_+}$, a linear map. If $x,y\in C^*_{i_+}$,
then $A_n(x-y)=A_n x-A_n y$ is a difference of two points of $C^*_n$, so
its norm is at most $\diam C^*_n\le1$. Choose a basis of $V_+$ consisting
of such differences; writing any $v\in V_+$ in this basis shows
$\abs{A_n v}\le K\abs{v}$, with $K$ independent of $n$. The same argument
for the inverse maps bounds the backward tail on $V_-$.

\emph{Step 2: a path with velocities in the spans has bounded speeds.}
Let $\gamma_0$ be a Lipschitz path, transported as above, such that at
almost every $t$ the velocity $\gamma_{i_+}'(t)$ lies in $V_+$ and
$\gamma_{i_-}'(t)$ lies in $V_-$. By Step~1, $\abs{\gamma_n'(t)}\le
K\abs{\gamma_{i_+}'(t)}$ for $n\ge i_+$, and similarly for $n<i_-$. For the
finitely many times $i_-\le n\le i_+$, each $\gamma_n$ is Lipschitz. Hence
$\sup_{n\in\Z}\abs{\gamma_n'(t)}<\infty$ for almost every $t$.

\emph{Step 3: such a path exists.} There are two cases.
\begin{itemize}[leftmargin=1.5em]
 \item \emph{One of the spans, say $V_+$, is a line.} Then $C^*_{i_+}$ is a
 compact connected subset of an affine line with more than one point, that
 is, a nondegenerate segment $[p,p']$. Put
 $\gamma_{i_+}(t)=p+t(p'-p)$, whose velocity lies in $V_+$. Transported
 back, the path $\gamma_{i_-}$ runs inside $C^*_{i_-}$, because
 $\Gamma_i(C^*_i)=C^*_{i+1}$. Its difference quotients are therefore differences
 of points of $C^*_{i_-}$, and its velocity lies in $V_-$ wherever it
 exists. If instead $V_-$ is a line, start from the segment $C^*_{i_-}$.
 \item \emph{Both spans equal $\R^2$.} Then any segment, say
 $\gamma_0(t)=(t,0)$, satisfies the condition of Step~2.
\end{itemize}
In both cases $\gamma_0$ is the image of a segment of nonzero speed under
a bi-Lipschitz map, so $\abs{\gamma_0(t)-\gamma_0(s)}\ge c'\abs{t-s}$ for
some $c'>0$. Hence $\gamma_0'(t)\neq0$ wherever it exists. By Step~2 the
speeds stay bounded at almost every $t$, which contradicts
\eqref{e:speed}.

This is where the dimension of the surface enters. A nonzero subspace of
$\R^2$ is either a line, which forces the continuum to be a segment that a
path can follow, or the whole plane, which places no restriction on the
direction of the path. 

\subsection{Making a direction propagate}
We briefly sketch how the model yields \eqref{e:speed}. 
This is done by investigating the dynamics near $Y(\Phi)$.

Each orbit in $Y(\Phi)$ is 
cut into blocks of length
$\ell\ge\ell_0$, and small shears make each block derivative $\Pi$
strongly saddle-like, with $\norm{\Pi},\norm{\Pi^{-1}}\ge e^{2\kappa\ell}$.
A vector at sine distance at least $b$ from the least expanded input line
of $\Pi$ is then stretched by at least $b\,e^{2\kappa\ell}$ and leaves the
block within $e^{-4\kappa\ell}/b$ of the most expanded output line $E$.
Consecutive blocks could cancel if $E$ were close to the least expanded
input line of the next block. To prevent this, a small oscillatory change
at each junction moves any velocity within $b$ of $E$ to one at least $2b$
away from that line. Once some exit velocity is within $b$ of $E$, it
therefore stays so at every later exit and its speed grows geometrically.
If no exit velocity is within $b$ of $E$, the inverse blocks make the speed grow
geometrically in backward time. Long stays near a periodic saddle are
handled by its hyperbolicity. The margin $b$ must be of order $1/\ell_0$,
but since it decays only polynomially, a large $\ell_0$ gives
$b\,e^{2\kappa\ell_0}\ge10$ and $e^{-4\kappa\ell_0}<b^2$, which is what the
argument needs. These estimates hold at almost every parameter of a
Lipschitz path and pass to the rescaled limits, which gives
\eqref{e:speed}.

\section{Theorem II: the class of a marked saddle}\label{s:saddle}
Sections \ref{s:saddle} and \ref{s:contacts} outline the proof of
Theorem~\ref{thm:II}.

Fix a continued saddle $P$ on an open set $\cU$ as in
Theorem~\ref{thm:II}. The class $C(P_g,g)$ varies upper semicontinuously
with $g$ (Section~\ref{s:prelim}), so the class of a nearby map stays in
any prescribed neighborhood of the original one. Strict cone estimates on
a neighborhood of a hyperbolic class therefore give the openness asserted
in Theorem~\ref{thm:II}. For the density, \cite{II} argues by
contradiction and supposes that an open subset $\cU'\subset\cU$ consists
entirely of maps whose marked class is not hyperbolic. All final smooth
maps of the construction must stay in $\cU'$. To lighten the notation we
write $P$ for $P_g$.

The argument has five steps. First, a piecewise smooth model is built
whose signed lift over the marked class is dominated
(Section~\ref{ss:dom}). Second, amplifying the folds makes the signed lift
uniformly hyperbolic (Sections \ref{ss:smoothfail} and \ref{ss:hyp}).
Third, exits of both invariant manifolds of $P$ show that the class
contains no expanding arcs (Section~\ref{ss:jac}). Fourth, a small
perturbation moves the class off the creases (Section~\ref{s:shared}).
Fifth, a smoothing preserves the hyperbolicity of the class, which
contradicts the assumption on $\cU'$ (Section~\ref{ss:last}).

\subsection{From long products to two invariant lines}\label{ss:dom}
For a linear map $A$ of the plane with singular values
$\sigma_1\ge\sigma_2>0$, the identity
\[
 \norm{A/\sqrt{\abs{\det A}}}^2=\sigma_1/\sigma_2
\]
turns exponential growth of normalized derivative products, uniform over
the set, into the criterion for domination of Bochi and Gourmelon
\cite[Theorem~A]{BG}. Domination gives invariant slow and fast lines, with
the ratio of their forward expansions bounded by $C\tau^n$ for some
$0<\tau<1$.

The first step gives arbitrarily large normalized products at every point
of a generic marked class. In coordinates transported up a tower of
disjoint iterates, one conjugates by the shears
$(x,y)\mapsto(x+d_i\sin(ky)/k,\,y)$ on the core of the tower. The change to
one step depends on $d_{i+1}-d_i$, while the product sees the full value of
$d_i$. Here the numbers $d_i$ increase slowly from $0$ to a large value
and return to $0$. A second excursion uses the cosine. At one peak the absolute shear
coefficient is at least $\max_i\abs{d_i}/\sqrt2$.

Large products can cancel. To obtain exponential growth, the construction
places small piecewise smooth shears between selected blocks so that their
expanding outputs avoid the next contracting inputs. This introduces
creases, contacts, regular orbits and the signed lift, in the sense of
Section~\ref{ss:vocabulary}. On the signed lift, which is compact, the
estimates hold uniformly. Consequently the signed lift has a dominated
splitting. See \cite[Theorem~5]{II}.

\subsubsection*{Walls}
Which shear to use is decided by a finite window of the itinerary of the
orbit, so the rule jumps across finitely many curves, the \emph{walls}.
The shear profile keeps its full slope up to each wall while its size
tends to zero there. An orbit of the class meeting a wall makes exactly
one passage of bounded length along it, where the rule gives no control.
One extra small shear just before each passage separates the incoming fast
line from the outgoing slow line, which restores the product estimate.

\subsubsection*{General position}
Generic small postcompositions, justified by the protected connecting
lemma, then arrange that each orbit in the marked class hits the creases
at most once.
This step uses a point of $W^u(P)$ or $W^s(P)$ outside the marked class.
Such an exit exists from the outset by \cite[Lemma~2]{II}; see
Section~\ref{ss:jac}.

\subsection{Why an immediate smoothing can fail}\label{ss:smoothfail}
When an orbit of the class hits a crease, the strict past determines an incoming fast vector $u$, and the
subsequent future determines a slow vector $s$ at the image. For the two
derivatives $D_0,D_1$ at the hit, set $c_i=\det(D_i u,s)$. 
Can we smooth the model at this point?
A smoothing interpolates between $D_0$ and $D_1$, and its transverse coefficient is then
\[
 c(t)=(1-t)c_0+t c_1,\qquad 0\le t\le1 .
\]
If $c_0$ and $c_1$ have equal signs, the interpolation is safe;
accordingly, \cite[Section~5.1]{II} first smooths every such contact, so
that only folds remain.
If the signs are opposite, we call the contact a \emph{fold}. Then at some
intermediate value the image of $u$ is
parallel to $s$, and the two long products can lose their separation. The
sign of $c_0c_1$ is independent of all orientation choices.

At this stage the lift is only dominated, and an ergodic measure may have
a zero exponent. Section~\ref{s:contacts} explains how the folds are used
to remove such measures. At folds, fine triangular oscillations within
fixed thin collars amplify the absolute transverse coefficient on both
sides at small determinant cost. The calculation at the original fold is
\[
 D_i\longmapsto D_i\pm5(D_1-D_0),\qquad
 \abs{c_i\pm5(c_1-c_0)}\ge4\abs{c_i} .
\]
The large relative gain costs little in absolute terms because the two
derivatives are close. The intermediate model still has creases.

\section{Theorem II: hyperbolicity, exits and the last perturbation}\label{s:contacts}

\subsection{From domination to uniform hyperbolicity}\label{ss:hyp}
On the dominated lift every ergodic measure has Lyapunov exponents
$\chi^s\le\chi^u$. Creases have measure zero by the single-visit property.
Two negative exponents would contract a small ball at a recurrent return
and produce a sink in the class of the saddle, which is impossible.
Reversing time excludes two positive exponents. Hence
$\chi^s\le0\le\chi^u$.

It remains to make these inequalities strict and uniform. Fix thin collars
around the folds and amplify the folds there by fine oscillations, as in
Section~\ref{ss:smoothfail}. We call a step \emph{marked} if it takes place in a
collar. Since each orbit in the class meets the creases at most once, marked
steps are far apart when the collars are thin, and domination restores the
narrow cones between them. In a thin collar, a marked step increases the
expansion in the fast direction by a factor of at least $2$ and changes the
determinant by a factor of at most $3/2$. Since
$\norm{A^{-1}}=\norm{A}/\abs{\det A}$ for a linear map $A$ of the plane,
the norm of the inverse product gains a factor of at least $4/3$ per marked
step. We now let the oscillations become finer while the collars stay fixed,
and consider an ergodic measure of the limit system. Let $p$ be its
frequency of marked steps.

\emph{Positive frequency.} If $p>0$, the gains accumulate and
\[
 \chi^u\ge p\log2>0,\qquad -\chi^s\ge p\log(4/3)>0 .
\]

\emph{Zero frequency.} If $p=0$, the support of the measure avoids the
collars. It is therefore a compact invariant set at a positive distance from
the original creases, and the model is regular near it. For generic
parameters every such set is hyperbolic. This follows from a smooth
approximation and the theorem of Pujals and Sambarino
\cite[Theorem~3.1]{PS}: for a $C^2$ surface diffeomorphism, a compact
invariant set with a dominated splitting all of whose periodic points are
hyperbolic saddles is either hyperbolic or contains a normally hyperbolic
periodic simple closed curve on which the return map is conjugate to an
irrational rotation. Such a curve attracts or repels a neighborhood, so it
cannot lie in the chain class of the saddle. Hence $\chi^s<0<\chi^u$ in this
case as well.

\emph{Uniformity.} The expansion rates along the two invariant lines are
continuous on the signed lift, and the set of invariant measures is compact.
The strict inequalities therefore give uniform hyperbolicity of the limit
system. It can be verified by finitely many cone tests, so it passes to the
model with sufficiently fine oscillations. The order of the choices matters:
the collars are fixed before the oscillations are refined, since otherwise
the support of a measure with $p=0$ could approach the original creases. See
\cite[Section~5 and Proposition~7]{II}.

\subsection{Exits rule out expanding arcs}\label{ss:jac}
The hyperbolicity just obtained concerns the signed lift of a model that
still has creases. It does not control the intermediate derivatives that a
smoothing introduces at a fold. We must therefore move the class off the
creases before smoothing, and for this we need to know that the class
contains no expanding arcs. This is the purpose of the present subsection.

We first recall a step made before the model is constructed.
An \emph{unstable exit} is a point of $W^u(P)$ outside $C(P,f)$. The
existence of an unstable exit is an open condition. Before constructing
the model, shrink the open set so that either an exit persists or $W^u(P)$
stays in the class throughout. Do the same for $W^s(P)$.

Suppose that $W^u(P)$ stays in the class. 
For generic maps the class equals
the homoclinic class of $P$ \cite[Proposition~2.12]{ABCD} (after \cite{BC}), and the closure of $W^u(P)$ is
Lyapunov stable \cite{BC}; hence the class is a Lyapunov stable homoclinic class.
Potrie's theorem \cite[Theorem~1.5]{Pot} then says that a dissipative
periodic point in the class would make it a hyperbolic attractor, which
the standing assumption on $\cU'$ forbids. Perturbations preserving
transverse connections \cite{Gou} upgrade this to a uniform bound on a smaller open
set,
\[
 j(Q)=\frac1{\abs{Q}}\sum_{x\in Q}\log\abs{\det Df_x}\ge\eta>0 ,
\]
for every saddle $Q$ homoclinically related to $P$, that is, with
transverse connections in both directions. Symmetrically, if $W^s(P)$
stayed in the class one would have $j(P)\le-\eta'$ for some $\eta'>0$.
The two bounds are incompatible, so at least one exit exists at the
outset.

After amplification, another generic postcomposition restores the
single-visit property and the transverse connections between regular
saddles in the class. Inclusion of $W^u(P)$ in the class would pass to the
model by taking limits of smoothings. Separated subintervals of $W^u(P)$
give disjoint orbit tubes avoiding the creases. Closing regular returns
transfers the Jacobian bound to long orbit segments. Branching compensates
for the small initial widths of the tubes, so the sum of their final areas
would grow exponentially on a surface of finite area. This is impossible.

Thus both exits can be secured, using the inverse map for the stable one.
A Lipschitz graph in a sufficiently narrow expanding cone inside the class
would yield a regular saddle, by iterating uncut subarcs and closing a
recurrent limit. The resulting unstable interval, the transverse
connections and the inclination lemma would put all of $W^u(P)$ in the
class. The exits therefore exclude such graphs in both time directions.
See \cite[Lemma~2 and Propositions 9 and 10]{II}.

\subsection{The last perturbation}\label{ss:last}
Once the argument of Section~\ref{s:shared} has moved the class off the
creases, smooth the model by local convolution. Both branch derivatives
are close to the original derivative, so the smoothing stays in the
prescribed open set $\cU'$. Upper semicontinuity keeps the new class in a
regular neighborhood on which local $C^1$ convergence preserves
hyperbolicity. This contradicts the assumption on $\cU'$ and proves the
density in Theorem~\ref{thm:II}.

\section{A shared step: removing contacts}\label{s:shared}
Let $F$ be a piecewise smooth model, $Z$ the union of its crease arcs, and
$K(F)$ the compact invariant set under consideration. For
Theorem~\ref{thm:II} it is the marked class. For Theorem~\ref{thm:III} it
comprises all remaining classes. In both cases $K$ varies upper
semicontinuously. In the reference model each orbit in $K$ hits $Z$ at
most once, the signed lift is hyperbolic, and the tangents of the creases
are transverse to both invariant lines. The set contains no nontrivial
graph in a narrow expanding cone in either time direction. The goal is
\[
 K(G)\cap Z=\varnothing
 \quad\text{for some }G=b\circ F\text{ with }b\text{ arbitrarily }C^1
 \text{ close to the identity}.
\]
The difficulty is that the set $K(G)$ itself depends on $b$. See
\cite[Theorems 12 and 14]{II} and \cite[Appendices D and E]{III}.

\subsection{How to obtain room for a perturbation}
For a nearby model, again denoted $F$, with $C^{1+\alpha}$ branches, a
first perturbation gives constants $D,L>1$ and a neighborhood $W$ of
$K(F)$ such that for all sufficiently large $N$ and all $z\in Z$,
\begin{equation}\label{e:room}
 F^i(z)\in W\ \ (\abs{i}\le LN)
 \quad\Longrightarrow\quad
 d_M(F^j(z),Z)>e^{-DN}\ \ (1\le \abs{j}\le N).
\end{equation}
To prove this one tracks pairs of exact visits to $Z$. In \cite{II} one
parameter moves the crease images. In \cite{III} one varies a single
coefficient among localized perturbations at many scales, keeping the
earlier orbit segment fixed. There are at most exponentially many branches
in $N$. After the second hit, expansion in the parameter and the absence
of expanding arcs make survival near the class exponentially unlikely in
the extra time. A large $L$ makes the exclusions summable. Transversality
then controls near visits.

\subsection{How to choose targets before knowing the new class}
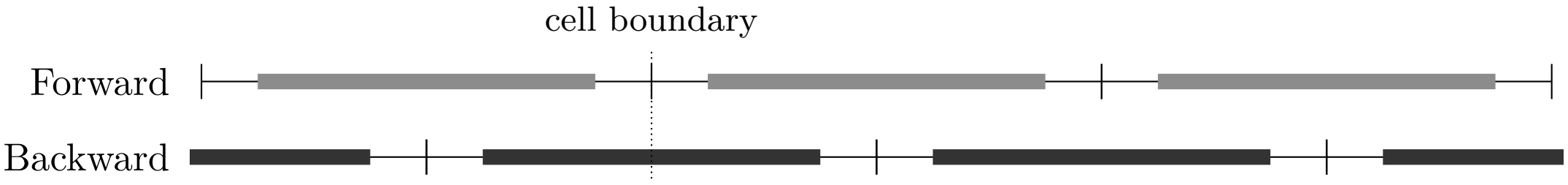
\begin{figure}[ht]
\centering
\begin{tikzpicture}[x=.51cm,y=.61cm, font=\small]
  \node[anchor=east] at (-.3,1.12) {Forward};
  \node[anchor=east] at (-.3,0) {Backward};
  \begin{scope}
    \clip (-.2,-.36) rectangle (24.2,1.5);
    \foreach \i in {0,8,16} {
      \draw[thin] (\i,1.12) --++ (8,0);
      \draw[black!45,line width=4pt] (\i+1,1.12) --++ (6,0);
      \draw (\i,.86)--(\i,1.38) (\i+8,.86)--(\i+8,1.38);
    }
    \foreach \i in {-4,4,12,20} {
      \draw[thin] (\i,0) --++ (8,0);
      \draw[black!80,line width=4pt] (\i+1,0)--++ (6,0);
      \draw (\i,-.26)--(\i,.26) (\i+8,-.26)--(\i+8,.26);
    }
  \end{scope}
  \draw[densely dotted] (8,1.56)--(8,-.32);
  \node[anchor=south,font=\footnotesize] at (8,1.55) {cell boundary};
\end{tikzpicture}
\caption{The two grids on a crease. Thick segments are the cores. A
forward cell boundary lies in the interior of a backward core.}\label{f:grids}
\end{figure}

Divide the relevant parts of $Z$ into cells of length $8r$, where
$r=e^{-n}$. Use one grid for forward time and a second grid, shifted by
$4r$, for backward time (Figure~\ref{f:grids}). In units of $r$ from each
left endpoint, the cores $[1,7]$ of the two grids together cover all
possible contacts. Each core is to be compressed toward a target in
$[2,6]$.

Spread this compression over $m=O(\log n)$ disjoint iterates, separated
using \eqref{e:room}, so that each factor is $C^1$-small. Denote the two
resulting changes of the arclength coordinate by $p_{+,G}$ and $p_{-,G}$.
They are realized so that
\[
 G^{\pm m}(s)=F^{\pm m}\bigl(p_{\pm,G}(s)\bigr) .
\]
Call $p_{\pm,G}(s)$ the \emph{label} of a contact $s\in K(G)\cap Z$: after
$m$ steps the perturbed orbit of $s$ follows the unperturbed orbit of its
label. For each sign, collect the labels
\[
 S_\pm=\bigcup_{G} p_{\pm,G}\bigl(K(G)\cap Z\bigr)
\]
over \emph{all} choices of targets. In each cell the middle part $[2,6]$
contains a gap of length at least $rn^{-A}$ in the corresponding set
$S_\pm$. Indeed, expanding to a fixed scale costs only $O(\log n)$ cuts by
\eqref{e:room}. Without a definite terminal gap, a limit would give a
forbidden expanding arc. Bounded distortion pulls the gap back with a
polynomial loss.

Choose the targets inside these gaps and compress each core into its gap.
A surviving contact belongs to some core. Its label must lie in $S_\pm$ by
definition, and in the complement of $S_\pm$ by construction. This
contradiction is the reason for collecting the labels before choosing the
targets.

\begin{remark}[Order of choices]\leavevmode
\begin{enumerate}[label=\textup{(\roman*)},leftmargin=2.2em]
 \item The count of cuts gives a gap exponent $\gamma$ that does not depend
 on the next two constants.
 \item Take $A>\gamma+1$ and compress by the factor $n^{-(A+2)}$.
 \item Take $m=\lceil B\log n\rceil$ with $B$ large, so that each of the $m$
 factors costs about $(A+2)/B$ in the $C^1$ distance.
 \item Let $n\to\infty$.
\end{enumerate}
\end{remark}

\section{Theorem III: from all classes to finitely many saddles}\label{s:finite}

Sections \ref{s:finite} and \ref{s:surgery} outline the proof of
Theorem~\ref{thm:III}. This section prepares it in three steps. First, conditions \hypT{}
and \hypH{} confine the problem to a neighborhood of the union $R$ of the
aperiodic classes, which is compact and totally disconnected; the rest of
the chain recurrent set consists of finitely many hyperbolic classes, which
are protected. Second, a single model $F$ is built near $R$ whose remaining
recurrent set $K(F)$ has a uniformly hyperbolic signed lift and whose
orbits hit the creases at most once. To apply the removal of contacts of
Section~\ref{s:shared}, it then remains to show that $K(F)$ contains no
expanding arcs. Third, this is reduced to a finite problem: every expanding
arc of a fixed size forces one of finitely many saddles to be saturated.
Section~\ref{s:surgery} then gives each of these saddles an exit.

\subsection{Where the perturbations can be made}
Let $f$ satisfy \hypT{} and \hypH. Under \hypH{} each chain class meeting
$\Per(f)$ is open relative to $\CR(f)$, by Theorem~\ref{t:ABCD}(a). Thus
the union of the aperiodic classes,
\[
 R=\CR(f)\setminus\bigcup_{P\text{ periodic orbit}}C(P,f),
\]
is compact and invariant. By Lemma~\ref{l:connected} every connected
subset of $R$ lies in one aperiodic class, so $R$ is totally disconnected
by \hypT.

If $R$ is empty, compactness already gives finitely many hyperbolic
classes, and $\CR(f)$ is hyperbolic. Otherwise $R$ has a basis of sets
that are relatively open and closed (\emph{clopen}). In particular $R$ can
be partitioned into finitely many disjoint small pieces lying in
coordinate disks. Outside any neighborhood of $R$, finitely many periodic
classes cover what remains of $\CR(f)$. These classes are protected in
disjoint hyperbolic neighborhoods.

\subsection{A common model on the remainder}
Fix a large integer $N_0$. By aperiodicity each point of $R$ has a clopen
neighborhood disjoint from its first $N_0-1$ images. Refine a finite
subcover to a clopen partition. Process the atoms in order, marking all
points except those fewer than $N_0$ iterates, in either time direction,
from an earlier mark. The marked set is clopen, and successive visits to it
are between $N_0$ and $2N_0$ steps apart. These disjoint towers allow the two
shear excursions of Section~\ref{s:saddle} to work on all of $R$ at once.
The strict estimates involve only finitely many iterates, so they hold on
a neighborhood of $R$.

The branch construction now covers the remaining recurrent set $K(F)$ of
the model, including any periodic classes left near $R$. Because $R$ is
totally disconnected, the shear rule is constant on clopen pieces and no
walls arise. Here amplification takes place on whole clopen regions where
adjacent blocks need a shear. Replace slopes $\pm a$ by oscillations of
slopes $\pm8a$ with the same local mean. Each amplified visit improves the
forward and inverse product estimates. Zero-frequency measures avoid these
clopen regions on their support, and \cite[Theorem~3.1]{PS} applies there
as in Section~\ref{s:contacts}. The irrational circle is excluded by a
different argument, since there is no marked saddle: such a circle would
lie in a single flat chart with its tangent in one narrow cone, which is
impossible for a closed curve. After setting aside finitely many
additional sinks and sources, one obtains hyperbolicity on the signed
lift. Every contact is a fold, and the crease tangents are transverse to
both lines. A separate generic perturbation limits each remaining recurrent
orbit to one crease hit. See \cite[Proposition~3]{III}.

\subsection{Why finitely many saddles suffice}
A Lipschitz graph in $K(F)$ with slopes bounded away from the slow
directions can be iterated, trimming it to avoid creases, until a regular
return yields a crossing of a local stable curve of a saddle $Q$.
Iterating the crossing fills the local unstable interval in the limit.
Consequently $W^u(Q)\subset C(Q,F)$. Call this \emph{unstable saturation}.

Fix a small length $d$ and finitely many chart cones about the fast lines.
Graphs in these closed cones of horizontal span at least $c d$, for a
fixed $c>0$, form compact families with uniform Lipschitz bounds. Each
crossing persists, so a finite subcover gives a finite list of saddles.
Repeat in reverse time. The list and the scale $d$ are fixed \emph{before}
any local changes.

\section{Theorem III: creating exits at a fixed scale}\label{s:surgery}

\subsection{A saddle at which to insert a sink}
Group the finitely many listed saddles by class. The regular connection
and escape arguments of \cite{III} exclude simultaneous stable and
unstable saturation in one remaining class. A class missing the creases is
already regular and hyperbolic and may be set aside. Consider a group
meeting a crease and saturated in the unstable direction. The reverse
argument handles stable saturation.

The saddle on the list may have the wrong Jacobian for creating a sink.
Starting from an unstable interval, retain separated subintervals whose
orbits stay away from creases. Subdivision in long blocks makes the
entropy loss per iterate arbitrarily small. For a suitable ergodic
measure $\mu$ on the resulting regular set, the forward count and the
inverse entropy bound give
\[
 \chi^u-\delta < h_\mu(F)\le-\chi^s,\qquad
 \text{hence}\quad\chi^u+\chi^s<\delta .
\]
Here the rates are per iterate, averaging the measure of a block over its
phases if needed. Regular closing gives a related saddle with mean
Jacobian $j$ arbitrarily small from above or already negative. A slight
derivative change preserving the invariant axes makes it dissipative, that
is, $j<0$. Keep transverse connections and arrange a homoclinic orbit
through a fold.

\subsection{How the fold creates an exit}
In linear coordinates at the auxiliary saddle, let the return multipliers
be $\alpha,\beta$ with $\abs{\alpha}>1>\abs{\beta}$ and
$\abs{\alpha\beta}<1$. After $\nu$ turns, small translations close an orbit
through the fold. Its two horizontal return slopes have opposite signs and
size comparable to $\abs{\alpha}^\nu$. Moving the crease inside a narrow
strip of width $w$ allows the central horizontal slope to have modulus
less than one. The other diagonal term is $O(\abs{\beta}^\nu)$ and the
product of the off-diagonal terms is $O(\abs{\alpha\beta}^\nu)$. A
weighted box therefore traps a sink. For suitable arbitrarily small strip
widths a piece of the unstable manifold enters the basin of the sink,
which gives an exit. Transverse connections pass the obstruction to
saturation to every listed saddle in the group. Distinct groups are
treated in disjoint neighborhoods. The derivative cost is controlled by
the original jump across the crease, with a factor independent of the long
return time. See \cite[Proposition~10]{III}.

\begin{remark}[Order of choices]\leavevmode
\begin{enumerate}[label=\textup{(\roman*)},leftmargin=2.2em]
 \item The list of saddles and the scale $d$ are fixed first.
 \item The preliminary changes that create the homoclinic fold are taken small.
 \item The number of turns $\nu$ is taken large for those changes.
 \item The width $w$ is taken small for that $\nu$.
 \item A final generic postcomposition is taken small for that $w$.
\end{enumerate}
\end{remark}

\subsection{Why a new, much smaller graph cannot escape detection}
A surviving graph would force saturation of some saddle, possibly of very
large period. Lemma~11 of \cite{III} grows an unstable interval of this
saddle back to the original scale $d$ in two stages.

\subsubsection*{Below a return-dependent scale $d_\nu$}
Follow a complete passage near the insertion. Call a return \emph{weak} if
it passes through the region where the large horizontal slope may be lost.
Two consecutive weak returns would enter the basin of the sink. On the
remaining set, a strong return or enough ordinary expanding blocks
compensate for a weak passage and for the losses from trimming.

\subsubsection*{From $d_\nu$ to $d$}
For fixed $\nu$, take the width $w$ so small that the points meeting the
support of the perturbation in one ordinary block can be discarded in an
interval of length at most $C_\nu w<d_\nu/10$. A retained subarc grows to
length $d$.

Let the preliminary changes tend to zero, taking long returns and then
small widths at each stage. A limiting graph triggers one of the original
persistent crossings, which contradicts the exit of a listed saddle.
Reversing time excludes the other direction. Removing contacts
(Section~\ref{s:shared}) and smoothing now give hyperbolicity of all of
$\CR(g)$, as required in Theorem~\ref{thm:III}.

\section{Components and orientation}\label{s:components}
For clarity the geometric constructions of Sections
\ref{s:continua}--\ref{s:surgery} were described on a connected surface.
Suppose that a component $M_0$ of $M$ belongs to a cycle of $k$ components
permuted by $f$, and put $h=f^k|_{M_0}$. For $x\in M_0\cap\CR(f)$, grouping
sufficiently fine chains in blocks of $k$ steps gives
\[
 \CR(h)=\CR(f)\cap M_0,\qquad
 C(x,f)=\bigcup_{i=0}^{k-1} f^i\bigl(C(x,h)\bigr).
\]
Conversely, a jump of an $h$-chain can be expanded by inserting $k-1$
exact steps of $f$. A return map $h'$ close to $h$ is realized by
postcomposing $f$ with $h'\circ h^{-1}$ on $M_0$ and with the identity
elsewhere. Thus the passage to the return map is locally open, generic
assertions pull back, and there are only finitely many cycles to treat.
Hyperbolic splittings are transported along the intermediate iterates.

The constructions do not depend on orientation, because they involve only
absolute values of Jacobians and the product $c_0c_1$ of the two fold
signs.

\end{document}